\documentclass[10pt, reqno]{amsart}
\usepackage{amsmath, amsthm, amscd, amsfonts, amssymb, graphicx, color}
\usepackage[bookmarksnumbered, colorlinks, plainpages]{hyperref}
\hypersetup{colorlinks=true,linkcolor=red, anchorcolor=green, citecolor=cyan, urlcolor=red, filecolor=magenta, pdftoolbar=true}
\usepackage{mathrsfs}

\newtheorem{theorem}{Theorem}[section]
\newtheorem{lemma}[theorem]{Lemma}

\newtheorem{corollary}[theorem]{Corollary}
\theoremstyle{definition}
\newtheorem{definition}[theorem]{Definition}

\theoremstyle{remark}
\newtheorem{remark}[theorem]{Remark}
\numberwithin{equation}{section}

\begin{document}
\setcounter{page}{1}

\title[Cohen-Lenstra heuristics
and class number zeta function]{Cohen-Lenstra heuristics
and class number zeta function}

\author[Igor V. Nikolaev]
{Igor V. Nikolaev$^1$}

\address{$^{1}$ Department of Mathematics and Computer Science, St.~John's University, 8000 Utopia Parkway,  
New York,  NY 11439, United States.}
\email{\textcolor[rgb]{0.00,0.00,0.84}{igor.v.nikolaev@gmail.com}}

\dedicatory{All data are available as part of the manuscript}




\begin{abstract}
We study distribution of the class numbers using ideas of  the $K$-theory of operator algebras. 
Namely,  it is proved that the real quadratic number fields satisfy the Cohen-Lenstra heuristics.
In particular, the share of such fields of  the class number $1$ is equal to $3/4$.
Our proof is  based on computation  of the local factor at infinity of the class number 
zeta function. 
\end{abstract}

\maketitle

\section{Introduction}
The Cohen-Lenstra heuristics is a series of observations coming from the experimental
data about  the class groups of number fields [Cohen \& Lenstra 1983] \cite{CohLen1}. 
Specifically, if $h(p)$ is the class number of the real quadratic field $\mathbf{Q}(\sqrt{p})$,
then for the prime $p\equiv 1\mod 4$: (a) the probabilty that $h(p)>x$  is asymptotic to
$\frac{1}{2x}$ and (b) $\sum_{p\le x} h(p)\sim\frac{x}{8}$ as $x$ tends to infinity
[Cohen \& Lenstra 1983] \cite[C12]{CohLen1} and [Hooley 1984]  \cite[Conjecture 9]{Hoo1}.
It is easy to observe from  $x=2$ in formula (a),   that the share of real quadratic fields  of  the class number $1$ is 
equal  to $\frac{3}{4}$, see item (v) of Section 3.3.

The aim of our note is a proof of (a) and (b) deduced from the formula of a local factor at infinity of the
class number zeta function (Theorem \ref{thm1.2},  Corollaries \ref{cor1.3} and \ref{cor1.4}). 
In particular, one gets a natural interpretation of the slope $\frac{1}{8}$ of the asymptote  at the RHS of item (b)  as the reciprocal of the total
number of roots of unity  in the imaginary quadratic fields; these are $\pm 1,\pm i$ and four 
Eisenstein units  $\frac{\pm 1\pm i\sqrt{3}}{2}$.  To formalize our results we shall use the following notation.

Denote by  $\# h$  the cardinality  of the set of imaginary quadratic fields 
\linebreak
$\{\mathbf{Q}(\sqrt{-d}) ~|~d>0\}$
of the class number $h$. Since for such fields $\# h<\infty $ for any $h\ge 1$, one can define
 a zeta function given by the Lambert series or, equivalently, by the Euler product
$\zeta (s):=\exp\left(\sum_{h=1}^{\infty} \frac{\# h}{h} \frac{s^h}{1-s^h}\right)=
\prod_{h=1}^{\infty} \left[(1-s^h)^{\frac{\# h}{h}}\right]^{-1}, ~s\in\mathbf{C}$. 
We call the latter a class number zeta function and prove that it
 is a rational function of the form \cite[Theorem 1.1]{Nik3}:
 \begin{equation}\label{eq1.0}
\zeta (s)= \frac{(1+s^2)(1-s^6)}{(1-s)^8}.
\end{equation}
In particular, the rationality of $\zeta (s)$ implies an estimate  $\# p\sim 2p$
\cite[Corollary 1.3 (ii)]{Nik3}. This result is supported by the experimental data
 [Watkins 2004] \cite[Table 4]{Wat1}. 
 However, for the general number fields the value of  $\# h$ is unbounded and therefore  $\zeta (s)$ is no longer a rational
 function.  Recall that  (\ref{eq1.0}) is derived from the local 
zeta function $Z_q(s)=\frac{\operatorname{char} \operatorname{Fr}_q^1}{(1-s)(1-qs)}$,
where $q=p^r$ and  $\operatorname{char} \operatorname{Fr}_q^1$ is the characteristic polynomial of the  Frobenius map on the first
($\ell$-adic) 
cohomology of an elliptic curve  \cite[Corollary 3.5]{Nik3}. On the other hand, the fundamental analogy between number
fields and function fields predicts a prime $p$ at infinity and a corresponding zeta function $Z_{\infty}(s)$ [Serre 1970] \cite{Ser1} and 
[Deninger 1991] \cite{Den1};  hence the definition.  
\begin{definition}\label{dfn1.1}
The local factor at infinity of the class number zeta function is 
the limit of Euler product of the form:
\begin{equation}\label{eq1.1}
\zeta_{\infty}(s):=\prod_{h=1}^{\infty}\lim_{\# h\to\infty} \left[(1-s^h)^{\frac{\# h}{h}}\right]^{-1}, ~s\in\mathbf{C}.
\end{equation}
\end{definition}
Let $\{\operatorname{Fr}_{\infty}^i  ~|~0\le i\le 2\}$ be the Frobenius map on the $i$-th (infinite-dimensional)  
Deninger cohomology group of an algebraic curve.  Denote by $\operatorname{char} \operatorname{Fr}_{\infty}^i$
the characteristic polynomial of  $\operatorname{Fr}_{\infty}^i$ [Deninger 1991] \cite[p. 245]{Den1}. Our main results can be formulated as follows.  
\begin{theorem}\label{thm1.2}
\begin{equation}\label{eq1.2}
\zeta_{\infty}(s)=\frac{\operatorname{char} \operatorname{Fr}^1_{\infty}}{\operatorname{char} \operatorname{Fr}^0_{\infty}
\operatorname{char} \operatorname{Fr}^2_{\infty}}. 
\end{equation}
\end{theorem}

\begin{corollary}\label{cor1.3}
The local factor at infinity of the class number zeta function of real quadratic 
number fields is given by the formula:
\begin{equation}\label{eq1.3}
\zeta_{\infty}(s)=\lim_{m\to\infty}\left[\frac{(1+s^2)(1-s^6)}{(1-s)^8}\right]^m. 
\end{equation}
\end{corollary}

\begin{corollary}\label{cor1.4}
{\bf (Cohen-Lenstra  heursistics)}
Let $h(p)$ be the class number of the real quadratic field $\mathbf{Q}(\sqrt{d})$,
where $p\equiv 1\mod 4$ is a prime. If $x\to\infty$, then:

\medskip
(a) probability that $h(p)>x$ is asymptotic to $\frac{1}{2x}$;

\smallskip
(b) $\sum_{p\le x} h(p)\sim\frac{x}{8}$. 

\medskip\noindent
In particular,  the share of real quadratic fields  of  the class number $1$ is 
equal  to $\frac{3}{4}$.
\end{corollary}

\medskip
\begin{remark}
Corollary \ref{cor1.4} is supported by the vast experimental data. 
It  has been verified for all primes $p\equiv 1\mod 4<2\times 10^{11}$ [te ~Riele  \& Williams 2003] \cite{RieWil1}. 
\end{remark}

\medskip
The paper is organized as follows.  A brief review of the preliminary facts is 
given in Section 2. Theorem \ref{thm1.2},  Corollaries \ref{cor1.3} and \ref{cor1.4} 
are proved in Section 3.

\section{Preliminaries}
We briefly review the class number zeta function,  local factors at infinity,  Riemann surfaces of infinite genus   and the Minkowski
question-mark function. 
The interested reader is referred  to   [Deninger 1991]  \cite{Den1},  [Feldman, Kn\"orrer \& Trubowitz 2003] \cite{FKT}, 
[Minkowski 1904] \cite{Min1},  [Panti 2008] \cite{Pan1},    [Pask \& Raeburn 1996] \cite{PasRae1},
[Serre 1970] \cite{Ser1}
and \cite{Nik1}, \cite{Nik2}, \cite{Nik3} for a detailed exposition.

\subsection{Class number zeta function}
Let $\# h$ be the cardinality  of a set of the imaginary quadratic fields   of the class number $h$.
The number $\# h$ is always finite and  defined for each $h\ge 1$. 
The class number zeta function $\zeta(s)$ is given by
the Lambert series or, equivalently, by  the Euler product:
\begin{equation}\label{eq2.1}
\zeta (s):=\exp\left(\sum_{h=1}^{\infty} \frac{\# h}{h} \frac{s^h}{1-s^h}\right)=
\prod_{h=1}^{\infty} \frac{1}{(1-s^h)^{\frac{\# h}{h}}} , \quad s\in\mathbf{C}. 
\end{equation}
To review the underlying rationality of (\ref{eq2.1}), 
let  $F: Drin_A^{r}(\mathfrak{k})\mapsto \mathscr{A}_{RM}^{2r}$ be a functor
from the category of Drinfeld  modules of rank $r\ge 1$   to a category 
of the noncommutative tori of dimension $2r$ \cite[Theorem 3.3]{Nik5}. 
Denote by  $\Lambda_{\rho}[a]$  the torsion submodule of  the $A$-module  $\overline{\mathfrak{k}_{\rho}}$.
It is known that  $F(\Lambda_{\rho}[a])=\{e^{2\pi i\alpha_j+\log\log\varepsilon} ~|~1\le j\le 2r-1\}$,
where $\varepsilon$ is a unit of the number field $\mathbf{Q}(\alpha_j)$ of degree $2r$ over $\mathbf{Q}$.  
Let  $k$ be the maximal subfield of the number field $K=\mathbf{Q}(F(\Lambda_{\rho}[a]))$ fixed by the action of 
all elements of the group $G\subseteq GL_r\left(A/aA\right)$ and let $k\subset(\mathbf{C} - \mathbf{R})\cup\mathbf{Q}$. 
In this case  the number field 
$K\cong k\left(e^{2\pi i\alpha_j +\log\log\varepsilon}\right)$
is a Galois extension of the field  $k\cong\mathbf{Q}(i\alpha_j)$,  such that  $Gal~(K |k)\cong G$ \cite[Corollary 3.4]{Nik5}. 
In particular,  $k\cong K$,  if and only if,   $i\alpha_j=e^{2\pi i\alpha_j +\log\log\varepsilon}$,
i.e.  $z_j=2\pi i\alpha_j$ is a fixed point of the map 
$f(z_j)=\lambda e^{z_j}$, where $\lambda=2\pi\log\varepsilon$. 
On the other hand, the class group $Cl~(k)\cong Gal~(K|k)\subseteq GL_r\left(A/aA\right)$  is trivial, if and only if,  
 $h:=|Cl~(k)|=1$.  Thus fixed points of the map  $f(z_j)=\lambda e^{z_j}$ are
  counting  the number $\# h$ of  fields $k$ with $h=1$.
In general, if $h\ge 1$,  then  $\# h$  is equal to the number of the least $h$-periodic points 
of the map $f(z_j)$ \cite[Lemma 3.1]{Nik3}. 
If  $k$ be an imaginary quadratic field,  then the corresponding  Drinfeld module has rank  $r=1$, i.e. 
one deals with a single function $f(z)=\lambda e^z$, where $\lambda=2\pi\log\varepsilon$
and $\varepsilon\in U$. The set $U:=\{\pm 1, \pm i, \frac{\pm 1\pm i\sqrt{3}}{2}\}$
consists of the eight roots of unity of degrees $1$ and $2$. 
Consider  a  function $f(z,\varepsilon)$ defined on the Riemann sphere $\mathbf{C}\cup\infty$. Such a function
 admits  a uniformization $\widetilde{f}$ on the double cover of the sphere by the disjoint union of four 
copies of complex tori $\mathbf{C}/(\mathbf{Z}+\mathbf{Z}\tau)$ \cite[Figure 1]{Nik3}. 
The number of  the $h$-periodic  points of   $\widetilde{f}$ is equal to 
such of the Gr\"ossencharacter $\psi(\mathscr{P})$ on $\mathbf{C}/(\mathbf{Z}+\mathbf{Z}\tau)$
as $\mathscr{P}\to 1$ \cite[Lemma 3.3]{Nik3}. 
In particular,  the known rationality of the local zeta function
implies such of  the function $\zeta (s)$. 
\begin{theorem}\label{thm2.1}
{\bf (\cite{Nik3})}
\begin{equation}\label{eq2.2}
\zeta (s)=
\frac{(1+s^2)(1-s^6)}{(1-s)^8}, \quad s\in\mathbf{C}.
\end{equation}
\end{theorem}

\subsection{Local factors at infinity}
Let $V$ be an $n$-dimensional smooth projective variety over a number field $k$
and let $V(\mathbf{F}_q)$ be a good reduction of $V$ modulo the prime ideal 
corresponding to  $q=p^r$.  Recall that the local zeta  $Z_q(s):=\exp\left(\sum_{m=1}^{\infty}
|V(\mathbf{F}_q)| \frac{s^m}{m}\right)$ is a rational function
\begin{equation}\label{eq2.3}
Z_q(s)=\frac{P_1(s)\dots P_{2n-1}(s)}{P_0(s)\dots P_{2n}(s)},
\end{equation}
where $P_0(s)=1-s$ and $P_{2n}(s)=1-q^ns$.
Each  $P_i(s)$ is   the characteristic polynomial of the Frobenius 
endomorphism $Fr_q^i : ~(a_1,\dots, a_n)\mapsto (a_1^q,\dots, a_n^q)$ 
acting on  the $i$-th $\ell$-adic cohomology group  $H^i(V)$ of variety $V$.  
 The number of  points on $V(\mathbf{F}_q)$  is given by the Lefschetz trace formula 
$|V(\mathbf{F}_q)|=\sum_{i=0}^{2n}(-1)^i  ~\operatorname{tr}~(Fr^i_q)$, 
where  $\operatorname{tr}$ is the trace of  endomorphism  $Fr^i_q$ [Hartshorne 1977]  \cite[pp. 454-457]{H}. 
The Hasse-Weil zeta function of $V$ is an infinite product
$Z_V(s)=\prod_p Z_q(p^{-s}),  \quad s\in\mathbf{C}$, 
where $p$ runs through all but a finite set of primes. 
Such a function encodes arithmetic of the variety $V$.
On the other hand,  the fundamental  analogy between number fields and function 
fields predicts a prime $p=\infty$ in formula (\ref{eq2.3}),
i.e.  the factor $Z_{\infty}(s)$.  Serre  constructed such local factors 
in terms of  the  $\Gamma$-functions attached to the Hodge structure on $V$
 [Serre 1970] \cite{Ser1}.   To define $Z_{\infty}(s)$  in a way similar to  finite primes,
Deninger introduced  an infinite-dimensional cohomology $H^i_{ar}(V)$
and  an action of Frobenius endomorphism $Fr_{\infty}^i:   H^i_{ar}(V)\to H^i_{ar}(V)$, 
such that  $\Gamma_V^i(s)\equiv \left(\operatorname{char}~Fr_{\infty}^i\right)^{-1}(s)$, where 
$\operatorname{char} ~Fr_{\infty}^i$ is   
the characteristic polynomial of $Fr_{\infty}^i$ [Deninger 1991]  \cite[Theorem 4.1]{Den1}. 
One can recast the local factors at infinity in terms of the K-theory of Cuntz-Pimsner algebras 
$\mathcal{O}_{A^i_{\infty}}$ [Pask \& Raeburn 1996]  \cite{PasRae1} as follows \cite{Nik1}.
Let $A^i_{\infty}\in GL_{\infty}(\mathbf{Z})$ be the infinite-dimensional integer matrix associated to the 
algebra $\mathcal{O}_{A^i_{\infty}}$. 
\begin{theorem}\label{thm2.2}
{\bf (\cite{Nik1})}
For every smooth  $n$-dimensional 
projective variety $V$ over a number field $k$
there exist  the Cuntz-Pimsner algebras $\mathcal{O}_{A^i_{\infty}}$,  
such that the local factor at infinity of $V$  
is given by the formula:
\begin{equation}\label{eq2.4}
Z_{\infty}(s)=\prod_{i=0}^{2n} \left( \operatorname{char} ~A_{\infty}^i \right)^{(-1)^{i+1}}.
\end{equation}
\end{theorem}
\subsection{Riemann surfaces of infinite genus}
Riemann surfaces of infinite genus are connected one-dimensional complex manifolds with infinitely many handles
[Feldman, Kn\"orrer \& Trubowitz 2003] \cite{FKT}. 
Specifically, such a surface $\mathscr{R}_{\infty}$ is given by a  finite number of the Riemann spheres  $\mathbf{C}P^1$  
joined  by infinitely many handles [Feldman, Kn\"orrer \& Trubowitz 2003] \cite[Section 5]{FKT}. 
If $(A_1, B_1, \dots)$ is a canonical homology basis of  $\mathscr{R}_{\infty}$,
one can define an asymptotic holomorphic structure of  $\mathscr{R}_{\infty}$ 
subject to a set $GH1-6$ of the geometric hypotheses,  {\it ibid.}  
In fact, the entire classical theory of
compact Riemann surfaces up to and including the Torelli Theorem extends to $\mathscr{R}_{\infty}$.
In particular, the de Rham cohomolgy groups  $H^i_{dR}(\mathscr{R}_{\infty})$
are well defined in terms of the $L^2$-cohomology  [Feldman, Kn\"orrer \& Trubowitz 2003] \cite[Part I]{FKT}.
\begin{definition}\label{dfn2.3}
The wedge sum  $\vee_{i=1}^{\infty}\mathscr{R}_{i}$ of the compact Riemann surfaces  $\mathscr{R}_{i}$ 
of genera $g_i$ is an infinite-genus Riemann surface $\mathscr{R}_{\infty}$ obtained 
by attaching $\sum_{i=1}^{\infty}g_i$ handles to the $\mathbf{C}P^1$. 
\end{definition}

\subsection{Minkowski question-mark function}
The question-mark function  [Minkowski 1904] \cite{Min1}
is a map  $?(x): [0,1]\to [0,1]$ defined by the formula 
\begin{equation}\label{eq2.5}
?([0; a_1, a_2, a_3\dots])=0, \underbrace{0,\dots,0}_{a_1-1},
 \underbrace{1,\dots,1}_{a_2},
  \underbrace{0,\dots,0}_{a_3}, 
  \dots
\end{equation}
where  $x=[0; a_1, a_2,\dots]$  is the continued fraction of the real number $x\in [0,1]$
and $?(x)=\sum_{k=0}^{\infty} \frac{\{0;1\}}{2^k}$ is the binary code of a real number $?(x)\in [0,1]$. 
The  $?(x)$ has the  following properties: (i) rational numbers are mapped to the dyadic rationals;
(ii) quadratic irrational numbers to the non-dyadic rationals; 
and (iii) non-quadratic irrational numbers to the irrational numbers
 [Minkowski 1904] \cite{Min1}. 
 There exists an extension  of $?(x)$ to  higher dimensions [Panti 2008] \cite{Pan1}.
Namely, an $m$-dimensional Minkowski question-mark function $?^m: \mathbf{R}^m/\mathbf{Z}^m\to  \mathbf{R}^m/\mathbf{Z}^m$
is a one-to-one continuous function which maps: (i) $m$-tuples of rational numbers to such of the dyadic rationals;
(ii) $m$-tuples of algebraic numbers of degree $m+1$ over $\mathbf{Q}$ to such of the non-dyadic rational numbers;
and (iii) $m$-tuples of remaining irrational numbers to such of the irrational numbers [Panti 2008] \cite[case $m\ge 1$]{Pan1}.

Let  $S_{g,k}$ be a  Riemann surface   of genus $g\ge 0$  with  $k\ge 0$ cusps.
Consider a cluster $C^*$-algebra $\mathbb{A}(S_{g,k})$ attached to a 
 triangulation of  $S_{g,k}$  \cite{Nik2}. 
Let $\{I_{\Theta}\subset \mathbb{A}(S_{g,k}) ~|~\Theta\in\mathbf{R}^{6g-7+2k}\}$
be a two-sided primitive ideal of $\mathbb{A}(S_{g,k})$. 
Such an ideal gives rise to a pair of distinct but closely related $C^*$-algebras:
(i) the quotient $C^*$-algebra $\mathbb{A}_{\Theta}:=\mathbb{A}(S_{g,k}) / I_{\Theta}$
by  the closed two-sided ideal $I_{\Theta}\subset \mathbb{A}(S_{g,k})$
\cite[Theorem 2]{Nik2}; 
(ii) the Cuntz-Pimsner algebra $\{\mathcal{O}_{A_{\infty}} ~|~A_{\infty}\in GL_{\infty}(\mathbf{Z})\}$ given by the 
formula  $\mathcal{O}_{A_{\infty}}\otimes\mathcal{K}\cong I_{\Theta}\rtimes_{\hat\alpha}\mathbb{T}$,
where $\mathcal{K}$ is the
$C^*$-algebra of compact operators, $\mathbb{T}\cong \mathbb{R}/\mathbb{Z}$  
and the crossed product is taken by  the Takai dual $\hat\alpha$ of an automorphism $\alpha$
of   $I_{\Theta}$ [Pask \& Raeburn 1996] \cite[Section 2.2]{PasRae1}.  
An explicit construction of the matrix  $A_{\infty}\in GL_{\infty}(\mathbf{Z})$ 
from  the Jacobi-Perron continued fraction of  $\Theta\in\mathbf{R}^{6g-7+2k}$
 is given by formulas (3.1), (3.2) and Lemma 3.2 of \cite{Nik2}.
 Likewise, one can construct a 
map $i:  K_0(\mathcal{O}_{A_{\infty}})\to K_0(\mathbb{A}_{\Theta})$ which 
coincides pointwise with the   Minkowski question-mark function \cite[Theorem 1.3]{Nik2}. 
The above result can be used to calculate  matrices $A_{\infty}^i\in GL_{\infty}(\mathbf{Z})$ 
in (\ref{eq2.4}) as follows. Let $r=3g-3+k$  and $\Theta=(1,\alpha_1,\dots,\alpha_{6g-7+2k})$. 
\begin{theorem}\label{thm2.3}
{\bf (\cite[Corollary 1.4]{Nik2})}
The matrices $A_{\infty}^i$ are similar to the Frobenius endomorphisms in formula (\ref{eq2.4}), i.e. 
$\{A_{\infty}^i\cong Fr_{\infty}^i ~|~0\le i\le 2n\}$. 
\end{theorem}

\section{Proof}

\subsection{Proof of Theorem \ref{thm1.2}}
For the sake of clarity, let us outline the main ideas. 
Consider a function $f(z,\varepsilon): \mathbf{C}^{2r-1}\to \mathbf{C}^{2r-1}$
on the complex sphere $\mathbf{C}^{2r-1}\cup\infty$ given by the formulas
$\{f(z_j,\varepsilon)=\lambda e^{z_j} ~|~1\le j\le 2r-1, ~\lambda=2\pi\log\varepsilon\}$,
where $\varepsilon\in U$ and $U\cong\mathbf{Z}^{r_1+r_2-1}$ is  Dirichlet's group of units
of the Galois extension of $\mathbf{Q}$ of degree $r_1+2r_2$,  i.e. $r_1r_2=0$.  
Notice that unless $r_2=1$ (imaginary quadratic fields), one gets $|U|=\infty$. 
We construct a uniformization  $\widetilde{f}$ of  the function $f(z,\varepsilon):\mathbf{C}^{2r-1}\to \mathbf{C}^{2r-1}$  deemed as a multivalued function 
of parameter $\varepsilon\in U$; this  goal is attained  on  the infinite-genus Riemann surface
$\mathscr{R}_{\infty}:=\vee_{j=1}^{\infty}\mathscr{R}_{2r-1}^{(j)}$, where $\mathscr{R}_{2r-1}^{(j)}$ are
 compact Riemann surfaces  of genus $2r-1$ (Lemma \ref{lm3.1}).  
By the construction, the value of $\# h$ in formula (\ref{eq1.1}) is equal to the number of $h$-periodic points of $\widetilde{f}$
(Corollary \ref{cor3.2} and \cite{Nik3}). 
The action of $\widetilde{f}$ on the de Rham cohomology  of  $\mathscr{R}_{\infty}$ defines the Cuntz-Pimsner algebras 
$\{\mathcal{O}_{A^i_{\infty}} ~|~0\le i\le 2\}$; those coincide with the algebras in Theorem \ref{thm2.2} (Lemma \ref{lm3.2}). 
Finally, we derive formula (\ref{eq1.2}) from specialization $n=1$ of the known  formula (\ref{eq2.4}) for the local factors 
at infinity (Lemma \ref{lm3.3}). We pass to a detailed argument.

\begin{lemma}\label{lm3.1}
The countable family of functions $\{f(z,\varepsilon): z_j\mapsto 2\pi e^{z_j}\log\varepsilon ~|~z\in \mathbf{C}^{2r-1}, ~\varepsilon\in U\cong\mathbf{Z}^{r_1+r_2-1}\}$
admits a uniformization by the single invertible entire function $\widetilde{f}$ on the  infinite-genus Riemann surface
$\mathscr{R}_{\infty}:=\vee_{i=1}^{\infty}\mathscr{R}_{2r-1}$, i.e. the wedge sum of  an infinite number of the compact Riemann 
surfaces of genus $2r-1$ (Definition \ref{dfn2.3}). 
\end{lemma} 
\begin{proof}
(i) Consider a  family of  functions $\{f(z_j,\varepsilon): z_j\mapsto \lambda e^{z_j} ~|~z_j\in \mathbf{C}, ~1\le z_j\le 2r-1\}$, 
where $\lambda=2\pi\log\varepsilon$ is presumed constant. 
We identify points of the Riemann sphere $\mathbf{C}\cup \{\infty\}\cong \mathbf{C}P^1$ by the involution of complex conjugation
$z_j\mapsto \overline{z}_j$, since $\lambda e^{z_j}$ and $\lambda e^{\overline{z}_j}$ generate the same Galois extension of $\mathbf{Q}$ 
\cite[Corollary 3.4]{Nik5}. 
In other words, we pass to the ramified two-fold cover $\mathscr{E}\to  \mathbf{C}P^1$, where  $\mathscr{E}\cong \mathbf{C}/(\mathbf{Z}+\mathbf{Z}\tau)$
is complex torus of modulus $\{\tau\in\mathbf{C} ~|~\Im\tau>0\}$. 
The product $A_{2r-1}:=\mathscr{E}_1\times\dots\times \mathscr{E}_{2r-1}$ is an abelian variety of dimension $2r-1$. We let $\mathscr{R}_{2r-1}$
be a compact Riemann surface of genus $2r-1$, such that its Jacobian $\operatorname{Jac} ~(\mathscr{R}_{2r-1})\cong A_{2r-1}$. 
It is easy to see, that the family of functions $f(z_j,\varepsilon)$ is defined by a single invertible entire function on the Riemann 
surface  $\mathscr{R}_{2r-1}$. Indeed, the invertible entire function $f(z_j,\varepsilon): \mathbf{C}P^1\to \mathbf{C}P^1$ defines an invertible entire function $\widetilde{f}_j$
on $\mathscr{E}$, since the map $\mathscr{E}\to  \mathbf{C}P^1$ is  given by a holomorphic function. On the other hand, the Abel-Jacobi map 
 $\mathscr{R}_{2r-1}\to \operatorname{Jac} ~(\mathscr{R}_{2r-1})\cong \mathscr{E}_1\times\dots\times \mathscr{E}_{2r-1}$
 commutes with the map $\widetilde{f}_j$ on each component $\mathscr{E}_j$;  hence one gets an invertible entire  function $\widetilde{f}$
 on the Riemann surface $\mathscr{R}_{2r-1}$. 

\medskip
(ii) Consider a countable family of functions $\{f(z,\varepsilon)=2\pi e^z\log\varepsilon ~|~z\in\mathbf{C}^{2r-1}\}$ indexed by  $\varepsilon\in U\cong\mathbf{Z}^{r_1+r_2-1}$, i.e. by the units 
of the Galois extension of degree $r_1+2r_2$ over $\mathbf{Q}$. 
In view of item (i), one gets a family of invertible entire functions $\{\widetilde{f}(z,\varepsilon) ~|~z\in\mathbf{C}\}$ on the Riemann surface  $\mathscr{R}_{2r-1}$. 
To obtain a single invertible entire function from such a family, consider the the wedge sum of  an infinite number of the compact Riemann 
surfaces $\mathscr{R}_{2r-1}$,  i.e. an infinite-genus Riemann surface $\mathscr{R}_{\infty}:=\vee_{i=1}^{\infty}\mathscr{R}_{2r-1}$  (Definition \ref{dfn2.3}).  
The countable  family of functions $\{\widetilde{f}(z,\varepsilon) ~|~z\in\mathbf{C}\}$ can now be reduced to a single invertible entire function $\widetilde{f}$ on the Riemann 
surface  $\mathscr{R}_{\infty}$. Indeed, each copy of $\mathscr{R}_{2r-1}$ corresponds to one of the units $\varepsilon$ and 
the wedge sum $\vee_{i=1}^{\infty}\mathscr{R}_{2r-1}$ is obtained as $\varepsilon$ runs through all units $U\cong\mathbf{Z}^{r_1+r_2-1}$.
The function $\widetilde{f}$ on $\mathscr{R}_{\infty}$ is therefore a unoformization of the multivalued function $\widetilde{f}(z,\varepsilon)$ defined 
on each copy of $\mathscr{R}_{2r-1}$. Such a function is invertible (except for the unique ramification point) and entire, since each   $\widetilde{f}(z,\varepsilon)$
has these properties.  

Lemma \ref{lm3.1} is proved. 
\end{proof}

\begin{corollary}\label{cor3.2}
Fixed points of the map $\{f^m(z,\varepsilon)~|~m\ge 1\}$ are bijective  with such of the map  $\{\widetilde{f}^m ~|~m\ge1\}$. 
\end{corollary} 
\begin{proof}
Recall that the map $f(z, ~\varepsilon=Const): \mathbf{C}^{2r-1}\to\mathbf{C}^{2r-1}$ is acting componentwise according to 
the formula $\{z_j\mapsto 2\pi e^{z_j}\log\varepsilon ~|~1\le j\le 2r-1\}$.  
 Thus the number of fixed points of the map $f^m (z, ~\varepsilon=Const)$ on $\mathbf{C}^{2r-1}$ is equal to such 
 of the map $\widetilde{f}^m$ on the Riemann surface $\mathscr{R}_{2r-1}$. 
 Likewise, if $\varepsilon\ne Const$, then function $f^m(z,\varepsilon)$ has the same number of fixed points as 
 function $\widetilde{f}^m$ on the surface $\mathscr{R}_{\infty}$. 
  \end{proof}

\begin{lemma}\label{lm3.2}
The linear transformations $\{A^i_{\infty}\in GL_{\infty}(\mathbf{Z}) ~|~0\le i\le 2\}$ induced by the map  $\widetilde{f}: \mathscr{R}_{\infty}\to \mathscr{R}_{\infty}$
on the $i$-th de Rham cohomology $H_{dR}^i(\mathscr{R}_{\infty})\cong\mathbf{Z}^{\infty}$ are Frobenius actions,
i.e. they satisfy formula (\ref{eq2.4}) for the local factors at infinity. 
\end{lemma} 
\begin{proof}
(i) Let  $\widetilde{f}: \mathscr{R}_{\infty}\to \mathscr{R}_{\infty}$ be the invertible map on the surface $\mathscr{R}_{\infty}$
constructed in Lemma \ref{lm3.1}.  Such a map has infinite order and therefore the dynamical sysytem $\{\widetilde{f}^m ~|~ m\in\mathbf{Z}\}$
is minimal on $\mathscr{R}_{\infty}$, i.e. there are no proper invariant subsets of    $\mathscr{R}_{\infty}$. 
In particular, matrices $A^i_{\infty}\in GL_{\infty}(\mathbf{Z})$ acting on  $H_{dR}^i(\mathscr{R}_{\infty})$ are irreducible and row-finite;
hence their corresponding Cuntz-Pimsner algebras $\{\mathcal{O}_{A^i_{\infty}} ~|~0\le i\le 2\}$ are correctly defined   [Pask \& Raeburn 1996]  \cite{PasRae1}. 

\medskip
(ii) Let  $S_{g,k}$ be a  Riemann surface   of genus $g\ge 0$  with  $k\ge 0$ cusps, such that $r=3g-3+k$. 
Let $\{I_{\Theta}\subset \mathbb{A}(S_{g,k}) ~|~\Theta\in\mathbf{R}^{6g-7+2k}\}$
be two-sided primitive ideals of $\mathbb{A}(S_{g,k})$. 
Then: (i) $\mathcal{O}_{A^1_{\infty}}\otimes\mathcal{K}\cong I_{\Theta}\rtimes_{\hat\alpha}\mathbb{T}$
and (ii) $\mathbb{A}_{\Theta}:=\mathbb{A}(S_{g,k}) / I_{\Theta}$,
where $\mathbb{A}(S_{g,k})$ is the cluster $C^*$-algebra $\mathbb{A}(S_{g,k})$ of a 
 triangulation of  $S_{g,k}$,   $I_{\Theta}$ 
is the closed two-sided ideal of  $\mathbb{A}(S_{g,k})$,
 $\mathcal{K}$ is the $C^*$-algebra of compact operators, 
$\mathbb{T}\cong \mathbf{R}/\mathbf{Z}$  
and the crossed product is taken by  the Takai dual $\hat\alpha$ of an automorphism $\alpha$
of   $I_{\Theta}$ [Pask \& Raeburn 1996] \cite[Section 2.2]{PasRae1}.

\medskip
(iii) 
As explained in Section 2.4, the $C^*$-algebras $\mathcal{O}_{A^1_{\infty}}$ and $\mathbb{A}_{\Theta}$
are linked by the  $K$-theory analog of the Minkowski question-mark function:
$K_0(\mathcal{O}_{A^1_{\infty}})\to K_0(\mathbb{A}_{\Theta})$. 
Equivalently, the algebras $\mathbb{A}_{\Theta}$ ($\mathcal{O}_{A^1_{\infty}}$, resp.) 
play the r\^ole of coordinate ring of the algebraic curve $\mathscr{R}_{2r-1}$ (the wedge sum $\mathscr{R}_{\infty}=\vee_{i=1}^{\infty}\mathscr{R}_{2r-1}$, resp.)
constructed in Lemma \ref{lm3.1}. 
Thus, by Theorem \ref{thm2.3} the linear transformations $\{A^i_{\infty}\in GL_{\infty}(\mathbf{Z}) ~|~0\le i\le 2\}$ 
are similar to the Frobenius actions of $\widetilde{f}$ on 
the $i$-th de Rham cohomology $H_{dR}^i(\mathscr{R}_{\infty})$. 

\bigskip
Lemma \ref{lm3.2} is proved. 
\end{proof}

\begin{lemma}\label{lm3.3}
$$\zeta_{\infty}(s)=\frac{\operatorname{char} \operatorname{Fr}^1_{\infty}}{\operatorname{char} \operatorname{Fr}^0_{\infty}
\operatorname{char} \operatorname{Fr}^2_{\infty}}.$$ 
\end{lemma} 
\begin{proof}
Let  $n=1$  for the local factors at infinity given by  formula (\ref{eq2.4}), i.e. :
\begin{equation}
\zeta_{\infty}(s)=\frac{\operatorname{char} A^1_{\infty}}{\operatorname{char} A^0_{\infty}
\operatorname{char} A^2_{\infty}}.
\end{equation}
In view of Lemma \ref{lm3.2},  the matrices $\{A^i_{\infty}\in GL_{\infty}(\mathbf{Z}) ~|~0\le i\le 2\}$
are similar in the matrix group $GL_{\infty}(\mathbf{Z})$  to the matrices $\{\operatorname{Fr}^i_{\infty}\in GL_{\infty}(\mathbf{Z}) ~|~0\le i\le 2\}$.
In particular,  their caharctersitic polynomials are equal, i.e. $\{\operatorname{char} A^i_{\infty}\equiv \operatorname{char} \operatorname{Fr}^i_{\infty}
~|~0\le i\le 2\}$. Lemma \ref{lm3.3} is proved.
\end{proof}

\bigskip
Theorem \ref{thm1.2} follows from Lemma \ref{lm3.3}.

\subsection{Proof of Corollary \ref{cor1.3}}
(i) If $k$ is a real quadratic number field, then the rank of the correponding
Drinfeld module is $r=1$, see Section 2.1 or \cite{Nik5}. 
Therefore the genus $g=2r-1$ of  the Riemann surfaces in Lemma \ref{lm3.1} is equal to $1$,
i.e. they are complex tori. In other words, the infinite-genus Riemann surface 
  $\mathscr{R}_{\infty}=\vee_{i=1}^{\infty}\mathscr{R}_{1}$ is the wedge sum of complex tori 
$\mathscr{R}_{1}$  (Definition \ref{dfn2.3}).

\medskip
(ii) To calculate an explicit formula for the local factor $\zeta_{\infty}(s)$ given in the general form (\ref{eq1.2}) by 
Theorem \ref{thm1.2}, let us recall \cite{Nik2} the $K$-theory of Minkowski question-mark function:
\begin{equation}\label{eq3.2}
K_0(\mathcal{O}_{A^1_{\infty}})\to K_0(\mathbb{A}_{\Theta}),
\end{equation}
where $A^1_{\infty}\cong \operatorname{Fr}^1_{\infty}$ and $\Theta=(1,\theta)$,
such that $\theta\in \{\pm 1,\pm i, \frac{\pm 1\pm i\sqrt{3}}{2}\}$ \cite{Nik3}.
Formula (\ref{eq3.2}) is similar to Cauchy's  theorem comparing residues at the finite
and infinite points of the holomorphic functions. In our case, such an analogy says that
the class number zeta functions of the imaginary (\cite{Nik3}) and real (Definition \ref{dfn1.1})   
quadratic number fields are dual to each other.

\medskip
(iii) One can  recast Definition \ref{dfn1.1} of $\zeta_{\infty}(s)$ given as 
the Euler product in an equivalent form of the Lambert series:
\begin{equation}\label{eq3.3}
\zeta_{\infty}(s):=\prod_{h=1}^{\infty}\lim_{\# h\to\infty}
\left[(1-s^h)^{\frac{\# h}{h}}\right]^{-1}
= 
\lim_{\# h\to\infty} \exp\left(\sum_{h=1}^{\infty}
\frac{\# h}{h} \frac{s^h}{1-s^h}
\right).
\end{equation}
Recall \cite{Nik3}  that $\# h$ is equal to the number of $h$-periodic of the map  
$f(z,\varepsilon): \mathbf{C}\to\mathbf{C}$.  In view of Corollary \ref{cor3.2},
it is equal to the number of $h$-periodic of the map  
$\widetilde{f}:  \mathscr{R}_{\infty}\to\mathscr{R}_{\infty}=\vee_{i=1}^{\infty}\mathscr{R}_{1}$. 
We denote by $\# h_i$ the number of $h$-periodic points of $\widetilde{f}$ of the $i$-th component
$\mathscr{R}_1$;  hence, one gets  $\# h=\sum_{i=1}^{\infty} \# h_i$. 

\medskip
(iv) Now equation (\ref{eq3.3}) can be written in the following form:
\begin{eqnarray}\label{eq3.4}
\zeta_{\infty}(s) &=&
\lim_{\# h\to\infty} \exp\left(\sum_{h=1}^{\infty}
\frac{1}{h} \sum_{i=1}^{\infty} \# h_i \frac{s^h}{1-s^h}
\right)=\nonumber\\
&=& \lim_{\# h\to\infty} \exp\left(\sum_{i=1}^{\infty}
 \sum_{h=1}^{\infty}  \frac{\# h_i}{h} \frac{s^h}{1-s^h}
\right).
\end{eqnarray}

On the other hand, we know from formulas (\ref{eq2.1}) and (\ref{eq2.2}) that:
\begin{equation}\label{eq3.5}
\zeta_i (s)=\exp\left(\sum_{h=1}^{\infty} \frac{\# h_i}{h} \frac{s^h}{1-s^h}\right)=
\frac{(1+s^2)(1-s^6)}{(1-s)^8}.
\end{equation}

Thus after the substitution of $\log \zeta_i (s)$ in (\ref{eq3.4}), one gets:
\begin{equation}\label{eq3.6}
\zeta_{\infty}(s) =
 \exp\left(\sum_{i=1}^{\infty}
 \log\zeta_i(s)\right)=
 \prod_{i=1}^{\infty}\zeta_i(s)=
 \lim_{i\to\infty}\left[\frac{(1+s^2)(1-s^6)}{(1-s)^8}\right]^i.
\end{equation}

\bigskip
Corollary \ref{cor1.3} is proved.

\subsection{Proof of Corollary \ref{cor1.4}}
(i) Using formulas (\ref{eq1.1}) and (\ref{eq1.3}), one can write the local 
factor at infinity of the class number zeta function of the fields $\mathbf{Q}(\sqrt{p})$
as follows:
\begin{equation}\label{eq3.7}
\zeta_{\infty}(s):=\prod_{h=1}^{\infty}\lim_{\# h\to\infty} \left[(1-s^h)^{\frac{\# h}{h}}\right]^{-1}=
\lim_{m\to\infty}\left[\frac{(1+s^2)(1-s^6)}{(1-s)^8}\right]^m.
\end{equation}

\medskip
(ii) To adapt  our notation to  [Cohen \& Lenstra 1983] \cite[C12]{CohLen1}, 
we let
\begin{equation}\label{eq3.8}
\left\{
\begin{array}{lll}
\# h & := & x\\ 
m & := & \mathbb{E} \left[h(p)\le x\right]= \sum_{p\le x} h(p),             
\end{array}
\right.
\end{equation}
where $\mathbb{E}$ is the expected value of the discrete random 
variable $h(p)$ to be at most $x$. Notice that both $\# h\to\infty $ and $m\to\infty$
as $x\to\infty$; hence the limits in formula (\ref{eq3.7}) are well defined.

\medskip
(iii) Let us linearize the LHS and RHS of equation (\ref{eq3.7}) at the point $s=0$. 
Such a linearization $\mathscr{L}_{LHS}(0)$ for the RHS  has the form:
\begin{equation}\label{eq3.9}
\mathscr{L}_{LHS}(0)=\lim_{x\to\infty} 
\frac{1}{(1-s)^x}
\prod_{h=2}^{\infty} \left[(1-s^h)^{\frac{\# h}{h}}\right]^{-1}=
\lim_{x\to\infty}
\left[1+x s+\mathcal{O}(s)\right]. 
\end{equation}
Likewise, a linearization $\mathscr{L}_{RHS}(0)$ gives us:
\begin{equation}\label{eq3.10}
\mathscr{L}_{RHS}(0)=
\lim_{m\to\infty}\left[\frac{(1+s^2)(1-s^6)}{(1-s)^8}\right]^m=
\lim_{m\to\infty}
\left[1+8m s+\mathcal{O}(s)\right], 
\end{equation}
where $m=\sum_{p\le x} h(p)$ is the expected value. 
It remains to compare the linear terms of (\ref{eq3.9}) and (\ref{eq3.10}) and get $x=8m$,
where $x$ and $m$ are given by formulas (\ref{eq3.8}). 
Hence one obtains  the Cohen-Lenstra heuristic formula, i.e. item (b) of Corollary \ref{cor1.4}:
\begin{equation}\label{eq3.11}
\lim_{x\to\infty} ~\sum_{p\le x} h(p)=\frac{x}{8}. 
\end{equation}

\medskip
(iv) Let us prove item (a) of Corollary \ref{cor1.4}. 
Recall that the expected value $\lim_{x\to\infty} ~\sum_{p\le x} h(p)=\frac{x}{8}$
is  given by the definite integral:
\begin{equation}\label{eq3.12}
\mathbb{E}[x]=\int_1^x uf(u)du=\frac{x}{8},
\end{equation}
where $f(u)$ is the probability that $u$  exceeds  the value $x$.
By the second part of fundamental theorem of calculus, 
 the derivative $\mathbb{E}'[x]=xf(x)=\frac{1}{8}$ and, therefore,
 $f(x)=\frac{1}{8x}$. 
On the other hand, condition $p\equiv 1\mod 4$ of Corollary \ref{cor1.4} implies that
$x$ belongs to a family $\{4k+1 ~|~k\in\mathbf{Z}\}$; hence it takes only the quarter of all possible values.
In other words,  $f(x')= \frac{1}{2x'}$, where $x'=4x$. 
Thus the probability that $h(p)>x$ is asymptotic to $\frac{1}{2x}$. 
Item (a) of Corollary \ref{cor1.4} is proved. 

\medskip
(v) Finally, let us show that the share of real quadratic fields  of  the class number $1$ is 
equal  to $\frac{3}{4}$. Indeed, according to the item (a) of Corollary \ref{cor1.4},  the probability that $h(p)>2$ 
is equal to $\frac{1}{4}$. 
Therefore  the probability that $h(p)\in \{1, 2\}$ is equal to $\frac{3}{4}$.  But the vaue  $h(p)=2$ is precluded,
since the class numbers of fields  $\mathbf{Q}(\sqrt{p})$ must be odd [Cohen \& Lenstra 1983] \cite{CohLen1}. 
Hence  the share of real quadratic fields  of  the class number $1$ is 
equal  to $\frac{3}{4}$.

\bigskip
Corollary \ref{cor1.4} is proved.

\section*{Data availability}
  
  Data sharing not applicable to this article as no datasets were generated or analyzed during the current study.
   
\section*{Conflict of interest}
On behalf of all co-authors, the corresponding author states that there is no conflict of interest.
  

\section*{Funding declaration}
The author was partly supported by the NSF-CBMS grant 2430454.

\bibliographystyle{amsplain}


\end{document}